\documentclass[vecarrow]{svmult}

\usepackage{makeidx}         
\usepackage{graphicx}        
\usepackage{psfrag}                             
\usepackage{multicol}        
\usepackage{amsmath}
\usepackage{amssymb}
\usepackage{amsfonts}
\usepackage{latexsym}
\usepackage[T1]{fontenc}
\usepackage{subfigure}                      
\usepackage{float}

\usepackage{mathptmx}         
\usepackage{bm}              

\begin{document}

\title{Two-scale convergence results for Maxwell system}
\index{Two-scale convergence results for Maxwell system}

\titlerunning{Two-scale convergence results for Maxwell system}

\author{Valeria Chiad\`o Piat, Keijo Ruotsalainen}

\authorrunning{Valeria Chiad\`o Piat, Keijo Ruotsalainen}

\institute{V. Chiad\`o Piat\at Politecnico di Torino, Torino, Italy, member of INdAM-GNAMPA\hfill\break
\email{valeria.chiadopiat@polito.it}\and
K. Ruotsalainen\at  University of Oulu, Oulu, Finland,\hfill\break
\email{keijo.ruotsalainen@oulu.fi}}

\maketitle

\index{Maxwell!equations, two-scale convergence}
\index{homogenized equations}

\bgroup


\bgroup 
\renewcommand{\b}{\beta}
\renewcommand{\c}{\gamma}
\newcommand{\n}{\nu}
\newcommand{\x}{\xi}
\renewcommand{\l}{\lambda}
\newcommand{\m}{\mu}
\newcommand{\h}{\chi}
\newcommand{\s}{\sigma}
\renewcommand{\t}{\theta}
\newcommand{\trans}{^{\rm T}}
\newcommand{\ds}{{\partial S}}
\renewcommand{\o}{\omega}
\newcommand{\bb}{\mathcal B}
\newcommand{\rr}{\mathcal R}
\renewcommand{\ll}{\mathcal L}
\renewcommand{\ss}{\mathcal S}
\renewcommand{\gg}{\mathcal G}
\newcommand{\vv}{\mathcal V}
\newcommand{\ww}{\mathcal W}
\newcommand{\Dminus}{(D$^{\omega-}$)}
\newcommand{\Nminus}{(N$^{\omega-}$)}
\newcommand{\Rminus}{(R$^{\omega-}$)}
\newcommand{\Vminus}{{\mathcal V}^{\omega-}}
\renewcommand{\Re}{\mathop\textrm{Re}}
\renewcommand{\Im}{\mathop{\rm Im}}
\newcommand{\mxy}{|x-y|}
\def\Wminus{{\mathcal W}^{\omega-}}
\def\regular#1{C^2(S^{#1})\cap C^1(\bar{S}^{#1})}
\def\holder#1{C^{\,\,#1,\alpha}(\partial S)}
\def\ppd#1{\dfrac{\partial}{\partial#1}}
\newcommand{\e}{\varepsilon}
\newcommand{\supsig}{^{(\sigma)}}
\newcommand{\up}{\upsilon}
\newcommand{\Up}{\Upsilon}
\newcommand{\p}{\psi}
\renewcommand{\a}{\alpha}
\newcommand{\f}{\varphi}
\newcommand{\F}{\Phi}
\renewcommand{\P}{\Psi}
\renewcommand{\d}{\delta}
\renewcommand{\k}{\kappa}
\newcommand{\sums}{\sum_{\s=1}^2}
\newcommand{\summ}{\sum_{m=0}^\infty}
\newcommand{\intl}{\int\limits}
\newcommand{\pd}{\partial}
\renewcommand{\D}{\Delta}

\newcommand{\Cc}{{\mathcal C}}
\newcommand{\Dd}{{\mathcal D}}
\newcommand{\Fill}{\makebox[6pt]{\hfill}}

\newcommand{\tr}{{\mathrm T}}

\allowdisplaybreaks

\abstract*{We compute the effective electromagnetic parameters of a dielectric media with high contrast, in the framework of two-scale convergence methods. The topic is inspired by scattering problems arising in modeling reconfigurable reflecting surfaces.}



\newcommand{\dx}{\,{\mathrm d}x}
\newcommand{\dy}{\,{\mathrm d}y}
\newcommand{\xeta}{\frac{x}{\eta}}
\newcommand{\rot}{\textrm{rot}\,}
\newcommand{\per}{\textrm{per}}
\newcommand{\roty}{\textrm{rot}_y\,}
\newcommand{\rotx}{\textrm{rot}_x\,}
\newcommand{\Div}{\textrm{div}\,}
\newcommand{\divx}{\textrm{div}_x\,}
\newcommand{\divy}{\textrm{div}_y\,}
\newcommand{\loc}{\textrm{loc}}
\newcommand{\eff}{\textrm{eff}}
\newcommand{\grad}{\textrm{grad}\,}
\newcommand{\supp}{\textrm{supp}\,}
\newcommand{\nep}{\textrm{e}} 
\newcommand{\kse}{\chi_{\Sigma_{\eta}}}
\newcommand{\YS}{Y\setminus\overline{\Sigma}}
\newcommand{\SG}{\Sigma\setminus\Gamma}
\newcommand{\CC}{\mathbb{C}}
\newcommand{\RR}{\mathbb{R}}
\newcommand{\Z}{\mathbb{Z}}
\newcommand{\R}{\textrm{Re}}
\def\wstarto{\ {\buildrel{*}\over{\rightharpoonup}}\ }
\def\2to{\ {\buildrel{2}\over{\rightharpoonup}}\ }
\newcommand{\wto}{\rightharpoonup}
\def\oS{\overline{\Sigma}}
\def\Ss{\Sigma^*}
\def\Se{\Sigma_\eta}
\def\wup{W^{1.2}_{\sharp}(Y,\mathbb{C}^3)}
\def\gr{\`} 

\section{Introduction}

In this paper, we study the time-harmonic Maxwell equations with frequency \(\omega\) in a locally periodic domain \(\Omega\subset \mathbb{R}^3\). The domain contains small identical inclusions arranged in periodic lattice with grid size \(\eta>0\): 
the new feature is to allow them to be non simply-connected.
The ambient media and the inclusions share the same positive permeability \(\mu_0\). The dielectric inclusions occupy a complex domain \(\Sigma_\eta\subset \Omega\) with a relative permittivity is \(\epsilon_\eta=1+\frac{i\kappa}{\eta^2}\), where \(\kappa>0\). In the complement \(\Omega\setminus \Sigma_\eta\)
the relative permittivity \(\epsilon_0\) is finite constant.  

We derive the homogenized equations in this complex geometry. They are again Maxwell equations with  effective parameters expressed by a cell-formula.  The essential feature is that we may produce artificial magnetism, i.e., the occurrence of an effective permeability \(\mu_\eff\neq 1\) in an originally non-magnetic material having the relative permeability \(\mu=1\). Moreover, an appropriate design of the micro-structure can bring out  an artificial magnetic tensor \(\mu(\omega)\), which depends on the design  and the frequency, i.e., properties that natural materials do not possess. 

.

\section{Maxwell system for high-contrast materials}

We will consider here the Maxwell system in its simplest form
\begin{align}
\rot E_\eta(x)&=i\omega\mu_0 H_\eta(x),\label{rotEeta}\\ 
\rot H_\eta(x)&=-i\omega\epsilon_0\epsilon_\eta E_\eta.\label{rotHeta}
\end{align}

The parameter $\eta>0$ takes into account the heterogeneity of the material, as will be explained below.

The system is understood in the distributional sense in $\RR^3$ and the electromagnetic field $(E_\eta, H_\eta)$ is induced by a given incoming electromagnetic field $(E^{in},\ H^{in})$ satisfying the Maxwell equations in vacuum such that the diffracted field 
\begin{equation}\label{diffracted}
    (E^d_\eta,H^d_\eta)=:(E_\eta-E^{in},\ H_\eta-H^{in})
\end{equation}
 satisfies the Silver-M{\"u}ller (or Wilcox) condition (see \cite{Wi56}, \cite{Ce96}, \cite{St41}) at infinity in the following form
\begin{equation}\label{SM}
    (E^d_\eta,H^d_\eta)=O\left(\frac{1}{|x|}\right)\quad \omega\epsilon_0\left(\frac{x}{|x|}\wedge E^d_\eta\right)-k_0H^d_\eta=o\left(\frac{1}{|x|}\right)
\end{equation} as $|x|\to +\infty$
with $k_0^2=\omega^2\epsilon_0\mu_0.$

\begin{definition}
Let \(\Omega, \Sigma\subset\mathbb{R}^3\) be  bounded smooth sets, with $\oS\Subset Y=(0,1)^3$. We assume that
\begin{itemize}
    \item[a)] $\Sigma$ and its complement $\Sigma^*=Y\setminus\oS$ are connected,
    \item[b)] there are $N\ge 1$ regular 2-dimensional surfaces (also called {\it cuts}) $\Gamma_j$, $j=1,\ldots, N$, such that $\Sigma\setminus\cup_{j=1}^N \Gamma_j$ is simply connected with Lispchitz boundary.
    \item[c)] Moreover, we assume that there are \(N\) regular 2-dimensional surfaces \(\Theta_j\Subset \Sigma^*,\ j=1,\dots,N,\) such that the set
    \begin{equation}\label{Zdef}
        Z=Y\setminus\overline{\Sigma\cup\{\cup_{j=1}^N{\Theta_j}}\}
    \end{equation}
    is simply connected.
\end{itemize}
\end{definition}
The assumption b) above means that $\Sigma$ is not  simply connected, but a certain regularity is assumed, namely, the genus of its boundary, i.e., its first Betti number \(b_1(\Sigma)\) is finite. This condition will play a role in the characterization of rotor-free vector fields and hence in the determination of the solution space of the cell problem for $H_0$.
The condition c) guarantees that we can close the holes of \(\Sigma\). We refer to \cite{Da90}, Section IX.1.3 for details.

Given $\eta>0$, we set $I_\eta:=I_\eta(\Omega)=\{i\in \Z^3:\eta i\in \Omega\}$
and denote by $\Sigma_\eta$ the locally periodic set of obstacles 
\begin{equation}\label{Se}  \Sigma_\eta=\cup_{i\in I_\eta}\eta(\Sigma+i).\end{equation} 
We assume that  the obstacles have the relative permittivity of order $\eta^{-2}$
\begin{equation}\label{epseta}
    \epsilon_\eta=\begin{cases}
        \begin{array}{ll}
              1+\frac{i\kappa}{\eta^2}\quad & \hbox{ if } x\in\, \Sigma_\eta, \kappa>0 \\
              1\quad  &\hbox{ if }x\in \RR^3\setminus\Sigma_\eta.
        \end{array}
    \end{cases}
\end{equation}

 \begin{theorem}\label{Wilcox}
Assuming the Wilcox radiation conditions \eqref{SM} then for every \(\eta>0\) the Maxwell system \eqref{rotEeta},\eqref{rotHeta} is uniquely solvable.

\end{theorem}

\begin{proof}
The existence and uniqueness follows from the paper by Wilcox \cite{Wi56} (see also \cite{Ce96}), Ch. 3).   

\end{proof}

Note that equations \eqref{rotEeta},\eqref{rotHeta} yield $\Div H_\eta=0=\Div(\epsilon_\eta E_\eta).$

\section{Estimates and two-scale limits}
In the following we will discuss the limit behaviour of the fields $H_\eta, E_\eta$ and of
\begin{equation}\label{Jeta}
J_\eta=\eta\epsilon_\eta E_\eta
\end{equation}
which is called \textit{the rescaled electric field}.
\begin{theorem}\label{bound_Thm}
Let the conditions of Theorem \ref{Wilcox} be valid. Then, for any open ball $B_R$ such that $\Omega\subset\subset B_R$ 
\begin{equation}\label{bound}
    \sup_\eta \left(||E_\eta||_{L^2(B_R)}+ ||H_\eta||_{L^2(B_R)}+||J_\eta||_{L^2(B_R)}+\right) <+\infty.
\end{equation}

\end{theorem}
The proof of the above result follows the lines of similar statements in the  paper \cite{Bo10}, it does not rely on the topological properties of $\Sigma$, and will be omitted here for brevity.
From the above estimates and the properties of two-scale convergence (see Section \ref{Tt}) we get the following convergence result.

\begin{theorem}\label{conv}
There exist $E_0, H_0,J_0 \in L^2(B_R\times Y;\CC^3)$ such that, 
\begin{equation}\label{2conv}
E_\eta\2to E_0, \quad H_\eta\2to H_0, \quad J_\eta\2to J_0,
\end{equation}
and
\begin{equation}\label{2conv-rot}
\eta \rot H_\eta\2to \rot_y H_0 
\end{equation}
as $\eta\to 0$. Moreover
\begin{equation}\label{weakEH}
E_\eta\wto E(x)=\int_YE_0(x,y)\, dy, \quad H_\eta\wto H(x)=\int_YH_0(x,y)\, dy, 
\end{equation}
weakly in $L^2(B_R)$. Outside $B_R$ the convergence is uniform.
\end{theorem}
\proof
Relying upon the bound \eqref{bound} and the compactness Theorem \ref{2scale-comp} of two-scale convergence, the result \eqref{2conv} follows directly for a subsequence. The whole sequence can be proved to converge, since the limits are uniquely determined as solutions of the homogenized problem (see Section \ref{macro-pbm}). Convergence \eqref{2conv-rot} is due to Theorem \ref{2srd}.
\endproof

\section{The cell problems}
In this section, we present the cell problems for the fields $E_0, H_0, J_0$. 
\begin{proposition}\label{E0}
If \eqref{bound} is fulfilled, then
\begin{align}
\roty\,E_0(x,y)&=0, \hbox{ in } \Omega\times Y \label{1} \\ 
\Div_y\,E_0(x,y)&=0  \hbox{ in } \Omega \times (Y\setminus \overline\Sigma) \label{2}\\
E_0&=0 \hbox{ in } \Omega\times \Sigma \label{3}\\
E_0(x,y)&\ \hbox{ is periodic in Y.  \label{4}} 
\end{align}
\end{proposition}
 
For \(E_0(x,y)\) holds the following expansion:
\begin{proposition}\label{propE0} 
\begin{equation}\label{E0formula}
       E_0(x,y)=\sum_{j=1}^3E_j(x) E^j(y)
\end{equation}
    with 
\begin{equation}\label{E}
    E(x)=\int_Y E_0(x,y)\, dy=\sum_{j=1}^3 E_j(x) e_j,
\end{equation}
\begin{equation}\label{E(y)}
    E^j(y)=e_j+\nabla\chi_j
\end{equation}
    and $\chi_j\in  W^{1,2}_\per(Y)$ such that
\begin{align}\label{chijharmonic} 
    \Delta\chi_j=0 \hbox{ in }\Sigma^*, \quad  \chi_j=-y_j \hbox{ in } \Sigma 
\end{align}
\end{proposition}

For the two-scale limits of the magnetic fields \(\{H_\eta\}\) and the rescaled electric fields \(\{J_\eta\}_\eta\), we have
\begin{proposition}\label{H0J0} If \eqref{rotEeta},  \eqref{rotHeta},  \eqref{Jeta},  and  \eqref{epseta} are fulfilled, then
\begin{align}
    \roty\,H_0+i\omega \epsilon_0J_0&=0\ \textrm{in}\ Y\label{CellPr}\\
    \divy\,H_0&=0\ \textrm{in}\ Y,\label{divfreeH}\\
    H_0,\ J_0 &\textrm{ are Y-periodic},\label{perioH}\\
    \roty\,J_0+\kappa\omega\mu_0H_0&=0\ \textrm{in}\ \Sigma\label{EqJ_oH_o}\\
    \divy\, J_0&=0\ \textrm{in}\ Y\label{divfreeJ}\\
    J_0&=0 \textrm{ in }Y\setminus\overline{\Sigma}.\label{zeroJ}
\end{align}
and $H_0(x,\cdot)\in W^{1,2}_\per(Y)$, for a.e. $x\in B_R$.
\end{proposition}
The proof is almost identical to that of Lemma 5.3 in \cite{Bo15}, but equation \eqref{EqJ_oH_o} is like in \cite{Bo10} because we have chosen their expression for $\epsilon_\eta$. The fact that $\Sigma$ is connected or simply connected plays no role here.  
First, we introduce the spaces
\begin{align}\label{X}
X(\Div,Y)&=\{u\in W^{1,2}_\sharp(Y)^3|\, \Div(u)=0\ \textrm{in } Y\}\\
\label{int}
X_0(\Div,\Sigma)&=\{u\in (W^{1.2}_{\sharp}(Y,\mathbb{C}^3)|\, \Div\,u=0\ \textrm{ in } Y,\ u=0 \textrm{ in } Y\setminus \overline{\Sigma}\},
\end{align}
which are closed subspaces of the Hilbert space $\wup$.

The solution space of the system of equations (\eqref{CellPr})-(\eqref{zeroJ}) is the null space of the operator
 \begin{equation}\label{T}
T(u,v)=(\rot u+i\omega\epsilon_0\,v,\rot v+\kappa\omega\mu_0\,u).
\end{equation}
The operator \(T:Z\to K\), where \(Z=X(\Div,Y)\times X_0(\Div,Y)\) and \(K=L^2(Y)^3\times L^2(\Sigma)^3=Z_0\), is linear and bounded. Moreover, we define the mapping  \(B:Z\to Z_0\) by asserting \(B(u,v)=(u, v_{|_\Sigma})\). It is compact since the canonical embeddings \(X_0(\Sigma)\subset  L^2(Y)^3\) and \(X_0(\Div,\Sigma)\subset  L^2(Y)^3\) are compact, respectively. 

Since the \(W^{1,2}\)-norm for the periodic function is equivalent with the norm \cite{Ce96,Ch15,Ch27}
\begin{align}\label{normequiv}
\|u\|_{W^{1,2}(Y)}&=
\Big(\int_Y\|\textrm{grad}\,u\|^2 \Big)^\frac12+\Big(\int_Y |u|^2\,\dy \Big)^\frac12\nonumber\\
&=\Big(\int_Y|\rot\,u|^2+|\Div\,u|^2\dy \Big)^\frac12+\Big(\int_Y |u|^2\,\dy \Big)^\frac12,    
\end{align}
we obtain 
\begin{align*}
\|(u,v)\|_Z&\leq \|\rot u+i\omega\epsilon_0\,v\|_{L^2(Y)}+
\|\rot v+\kappa\omega\mu_0\,u\|_{L^2(\Sigma)}\\
&+\kappa\omega\mu_0\|u\|_{L^2(Y\setminus\Sigma)}
+(1+\omega\epsilon_0)\|v\|_{L^2(\Sigma)}+(1+\kappa\omega\mu_0)
\|u\|_{L^2(Y)}\\
&\leq \|T(u,v)\|_K+C\|B(u,v)\|_{Z_0}.
\end{align*}
Applying the Peetre lemma (see, e.g., \cite[Lemma 3, Section 8]{Pe61} as in the books \cite{Da90} and \cite[Lemma 6]{Ta82}), we conclude the following theorem
\begin{theorem}
The solution space of 
system \eqref{CellPr}-\eqref{zeroJ} is finite dimensional.
\end{theorem}

\begin{remark}
The important thing in this proof is that the topological form of \(\Sigma\) is irrelevant. What we need is that the canonical injection from \(W^{1,2}(Y)\) onto \(L^2(\Sigma)\)
is compact. Actually, this is true, since the embedding \(W^{1,2}(Y)\) onto \(L^2(Y)\) is always compact and the restriction $v\in L^2(Y)\mapsto v_{|\Sigma}\in L^2(\Sigma)$ is always continuous. 
\end{remark}
\bigskip
The next step is to establish a variational property of the system \eqref{CellPr}-\eqref{zeroJ}, in order to explicitly  build a basis for its solutions' space. To simplify the notation, for $x\in B_R$, we set $u=H_0(x,\cdot)$, $v=J_0(x,\cdot)$.

Since we are looking for solutions $u,v\in L^2( Y, \CC^3)$, then necessarily the vector field $u$ should belong to the space $X$ defined by
\begin{equation}\label{XX}
X=\{u\in W^{1,2}_{\per}(Y;\CC^3): \rot u = 0 \hbox{ in } \Sigma^* \}
\end{equation}
Let us now introduce the sesqui-linear form $b:X\times X\to \CC$, defined by
\begin{align}\label{b}
b(u,\varphi)&=\frac1\kappa\int_{\Sigma}\rot u\cdot \rot \overline\varphi \, dy + \int_Y \Div u\, \Div \overline\varphi dy
-ik_0^2 \int_Y  u \cdot \overline\varphi \, dy 
\end{align}

\begin{proposition}\label{bb}
Let $b$ be defined by \eqref{b}. Then following statements hold true.
\begin{enumerate}
\item
The sesqui-linear form $b$ defined by \eqref{b} is coercive and continuous.  
\item For any $f\in X'$, being $X'$ the dual space of $X$, the variational identity
\begin{equation}\label{bf}
b(u,\varphi)=\langle f, \varphi\rangle, \quad\forall \varphi\in X
\end{equation}
has a unique solution $u\in X$.
\item
A pair $(u,v)\in X\times X$, with $u$ solution of \eqref{bf} and  $v=\frac{i}{\omega\epsilon_0}\rot u$, is a solution of \eqref{CellPr}, if and only if $f\in {\cal F}_{\Sigma}$
with
\begin{equation}\label{FSigma}
{\cal F}_{\Sigma}=\{f\in X': \Div f=0 \hbox{ in } Y, f=0 \hbox{ in } \Sigma \}
\end{equation}
\end{enumerate}
\end{proposition}
\proof 
The proof will been presented in \cite{Ch27}.

The next step is to construct the null space of the operator \(T\) defined above in \eqref{T}.
Since we assumed that \(\Sigma\) is topologically equivalent with a \(N\)-handled torus, we have \(b_1(\Sigma)=N\). Then, according to Hodge-Morrey theory, the space of vector fields (i.e. harmonic knots)
\begin{align}\label{HKnots}
\mathbb{H}_1(\Sigma)&=\{\chi\in L^2(\Sigma;\mathbb{C}^3):\, \rot(\chi)|_\Sigma=0,\, \Div(\chi)|_\Sigma=0,\ \chi\cdot\nu|_{\partial \Sigma}=0\}
\end{align}
 is \(b_1(\Sigma)\)-dimensional with the basis functions \(\chi_{a,j},\ j=1,\dots,N\). They can be chosen to satisfy the following jump conditions on the cuts \(\Gamma_j,\ j=1,\dots, N\):
\[[\chi_{a,j}\cdot\nu]|_{\Gamma_i}=\delta_{ij},\ [\nabla\chi_{a,j}\cdot\nu]|_{\Gamma_i}=0,\ \forall\ i,j=1,\dots,N.\]
Their zero-extensions to \(\Sigma^*\) are divergence-free and the averages over \(Y\) are zero: \(\int_Y\,\chi_{a,j}\,dy=0\). We define the surface fields by setting
\begin{equation}\label{Kaib}
    \chi_{b,j}:=\nu\times \chi_{a,j}.
\end{equation}

\begin{lemma}\label{L31}
    Let \(f\in\mathcal{F}_\Sigma\) and \(u\) be the unique solution of the variational equation \eqref{bf}. Then we have
    \begin{enumerate}
        \item The pair \((H_0,J_0)=(u,\frac{i}{\omega\epsilon_0}\rot(u))\) is the solution of the cell problem, and there holds the identity
        \[-ik_0^2\int_Y\,H_0\,dy=\int_Y\,f:=(f,1).\]
        \item Assume that \(u\) satisfies the conditions
        \[\int_Y\,u\,dy=0,\ \int_{\partial\Sigma}\,u\cdot \chi_{b,j}\,ds=0\quad\forall\ j=1,\dots,N.\]
        Then \(u=0\).
    \end{enumerate}  
\end{lemma}
\begin{proof}
For the proof, we refer to \cite{Bo10, Ch27}.
\end{proof}
Next we will introduce the shape functions which are needed in the computation of the effective material tensors in the homogenized media.
\begin{proposition}\label{Shape}
The solution space of the cell problem \eqref{CellPr} is \((N+3)\)-dimen\-sional, and it is spanned by shape functions 
\[\{(H^k(y),J^k(y)),\ (H^{0,j}(y),J^{0,j}(y))\}\ \ k=1,2,3,\ j=1,\dots,N,\] 
which are uniquely defined by the normalization conditions
\begin{align*}
\int_Y\,H^k(y)\,dy&=\nep_k,\int_{\partial\Sigma}\,H^k(y)\cdot \chi_{b,j}\,ds=0,\ \int_Y\,H^{0,i}(y)\,dy=0, \\
\int_{\partial\Sigma}\,H^{0,i}(y)\cdot\chi_{b,j}y\,ds
&=\int_\Sigma\,J^{0,i}\cdot\chi_{a,j}\,dy=\delta_{ij}, k=1,2,3,\ i,j=1,\dots,N,
\end{align*}
where the vector field 
\(J^{0,i}=\frac{i}{\omega\epsilon_0}\rot(H^{0,i})\).
\end{proposition}
\begin{proof}    
Let us define 
\(\mathcal{V}=\{u\in X:\ (u,\frac{i}{\omega\epsilon_0}u) \textrm{ solves }\eqref{CellPr}\}\). We already know that \(\dim(\mathcal{V})=N+3\). To construct the shape functions, we introduce the mapping 
\(\mathcal{L}:\mathcal{V}\to\mathbb{C}^{N+3}\) by setting
\[
\mathcal{L}(u)=
\Big(\int_Y\,u, \,(\int_{\partial\Sigma}\,u\cdot\chi_{b,j})_{j=1}^{N} \Big).
\]
By Lemma \ref{L31} the mapping is an injection. Since it is linear, it is necessary also a bijection. The shape functions are defined by setting
\begin{align*}
H^k(y)&=\mathcal{L}^{-1}(\nep_k,0)\ k=1,2,3,\
H^{0,j}(y)=\mathcal{L}^{-1}(0,\nep_{j+3})\ j=1,\dots,N,
\end{align*}
where \(\nep_k,\ k=1,\dots,N+3\) are the natural basis vectors in \(\mathbb{C}^{N+3}\). Because \(\rot(H^{0,j})=i\omega\epsilon_0 J^{0,j},\ j=1,\dots,N\), we get by the Green formula
\begin{align*}
\int_{\partial\Sigma}\,H^{0,j}\cdot \chi_{b,(0,k)}\,ds&=
\int_{\partial\Sigma}\,H^{0,j}\cdot (\nu\times\chi_{a,(0,k)})\,ds=\int_{\Sigma} J^{0,j}\cdot \chi_{a,(0,k)}\dy=\delta_{j,k}. \qed
\end{align*}
\end{proof}
We can now  summarize the results of the previous Proposition \ref{Shape} and \ref{propE0} as follows. The two-scale limits can be written for \(x\in\Omega\) as 
\begin{align}\label{HEJ1}
E_0(x,y)&=\sum_{k=1}^{3}E_k(x)E^{k}(y),\\
H_0(x,y)&=\sum_{k=1}^{3} H_k(x) H^k(y)+\sum_{k=1}^{N}j_k(x)H^{0,k}(y), \label{HEJ2}\\
J_0(x,y)&=\sum_{k=1}^{3} J_k(x) J^k(y)+ 
\sum_{k=1}^{N} J_{0,k}(x)J^{0,k}(y).\label{HEJ3}
\end{align} 
The scalar function \(j_k(x)\) is (apart scaling) the total electric current (mesh current) around the hole at the point \(x\). Physically, these rotating currents create the "artificial magnetism" in the structure. To be more precise, \(j_k(x)\) is the flux of the field \(J_0(x,y)\) through the cross section \(\Gamma_k\), i.e., the cut.

\section{The macroscopic problem}\label{macro-pbm}
In this section we discuss the homogenized problem. The first step is to define the, so called, effective or homogenized permittivity and permeability coefficients.
Now, as in \cite{Bo10}, we set
\begin{equation}\label{N}
\epsilon_{kl}^{\eff}=N_{kl}=\int_Y E^k\cdot\overline{E^l}\, dy=\delta_{kl}+\int_{\partial(Y\setminus\overline{\Sigma})}
(E^k\cdot \nu) y_l
\end{equation}
where vectors $E^k$ are defined in Proposition \ref{propE0}. 

Let $\gamma_l$ be a line segment joining two points on opposite faces of the unit cube $Y$, which are orthogonal to the unit vector $e_l$ and such that $\gamma_l\subset Z$, where \(Z\) the simply connected set defined in \eqref{Zdef}. Actually, we can replace the line with any curve joining two directly opposite points on the boundary of the cube \(Y\). The essential property for the curve is that it is included in \(Z\).

Let us define for every basis function  
\(u\in \{H^1,H^2,H^3,H^{0,1},\dots,H^{0,N}\}\) 
the vector \(M(u)\) by the formula
\begin{equation}\label{Mvector}
M(u)\cdot e_l:=\int_{\gamma_l} u\cdot e_l, \quad l=1,2,3.
\end{equation}
Let us denote the vectors as
\begin{align*}
M_k&=M(H^k),\ M_{0,j}=M(H^{0,j})\quad 
\quad k=1,2,3,\ j=1,\dots,N,
\end{align*}
and define the circulation matrix by setting
\begin{equation}\label{M}
\mathcal{M}=\begin{bmatrix}
M_1&M_2&M_3&M_{0,1}&\cdots&M_{0,N}
\end{bmatrix}
\end{equation}

\begin{lemma}\label{propM}
The columns of the matrix $\mathcal{M}\in \CC^{(3+N)\times 3}$ defined in \eqref{M} have the following property:
\begin{equation}\label{MM}
M_\alpha\times e_l=\int_Y H^\alpha(y)\times E^l(y)\, dy, \ \forall \alpha.
\end{equation}
\end{lemma}
The proof of this Lemma is the same as in \cite{Bo10}, Lemma 3.3,  so omitted here. 

Assuming the mirror symmetry with respect to all coordinate planes the matrix
\begin{equation}\label{M-bulk}
    M=(M_{kl})_{k,l=1}^3\in \mathbb{C}^{3\times 3}.
\end{equation}
 is diagonal, which is not the case in general situation. However, there holds
\begin{theorem}\label{NegDef}
The real part of the circulation matrix \(M\) is positive definite and \(\Im\{M\}\) is negative definite.
\end{theorem}
\begin{proof}
    Let \(x=(x_1,x_2,x_3)\in\mathbb{C}^3\setminus\{0\}\) and define
    \[H^x=\sum_{k=1}^3 x_kH^k(y),\ g_x=\sum_{k=1}^3 x_kg_k,\]
    where \(g_k\) is any divergence-free \(L^2\)-vector field which vanishes in \(\Sigma\cup\{\cup_{k=1}^N\Theta_k\}\) and \(\int_Y\,g_k=e_k\). The vector field \(g_k\) actually is the data for the solution \(H^k\), Namely, we have \(b(H^k,w)=-ik_0^2\int_Y g_k\cdot \overline{w}\).
    The form
    \begin{align*}
    B(u,&w)=b(u,\overline{w})=
    \frac{1}{\kappa}\int_\Sigma\rot(u)\cdot\rot(w)+
    \int_Y\Div(u)\Div(w)-ik_0^2\int_Y uw
    \end{align*}
    is symmetric and bilinear. Since \(B(H^k,w)=-ik_0^2\int_Y g_k\cdot \overline{w}\), we obtain
    \[-ik_0^2 M_{kl}=B(H^k,H^l)=-ik_0^2 M_{lk}.\]
    In other words, \(M\) is complex symmetric. Using the test function \(v=H^x\) we obtain
    \[
    x^\ast Mx=\int_Y |H^x|^2dy-\frac{i}{\kappa k_0^2}\int_\Sigma 
    |\rot(H^x)|^2\,dy.
    \]
    Hence \(\Re(M)\) is positive definite and \(\Im(M)\) negative semi-definite. Assuming \(\rot(H^x)=0\), then it would be periodic, rotor-free and divergence-free \(Y\), i.e., a constant. Since in \(\Sigma\) there holds \(\rot(\rot(H^x))=-ik_0^2\kappa H^x\), this would imply that \(H^x\equiv 0\), which is a contradiction to the assumption that \(x\neq 0\). Hence the imaginary part of \(M\) is negative definite.
\end{proof}

According to \eqref{HEJ2}, we have
\[H_0(x,y)=\sum_{k=1}^3H_k(x)H^k(y)+\sum_{l=1}^N j_l(x)H^{0,l}(y).\]
According to the Faraday equilibrium law for all loops around the holes, in \cite{Ch27} we will show that, for special geometries, the mesh currents \(j_l(x)\) depend linearly on \(H(x)\):
\begin{equation}\label{Lambda}
    j(x)=\Lambda(\omega,\kappa) H(x),\ \Lambda(\omega, \kappa)\in \mathbb{C}^{N\times 3},
\end{equation}
where 
\(j(x)=\begin{bmatrix}j_1(x)&\cdots&j_N(x)\end{bmatrix}
\in\mathbb{C}^N\). The matrix \(\Lambda(\omega,\kappa)\) does not depend on \(x\), but it depends on the frequency \(\omega\), \(\kappa\) and the geometry of the micro-structure. 

\section{The homogenized problem}

By Theorem \ref{conv}, \(H(x)=\int_YH_0(x,y)\dy\) and \(E(x)=\int_Y E_0(x,y)\) are the weak limits in \(L^2\) of the sequences \(\{H_\eta\}_\eta\) and \(\{E_\eta\}_\eta\), respectively. Then for every admissible test function \(\psi\in C^\infty_0(\Omega)\) we have
\[
\int_\Omega \rot(E_\eta)\cdot\overline\psi \dx=i\omega\mu_0\int_\Omega H_\eta\cdot\overline\psi \dx.
\]
On the left hand side the integration by parts provide
\[
\int_\Omega E_\eta\cdot\rot(\overline\psi) \dx=i\omega\mu_0\int_\Omega H_\eta\cdot\overline\psi \dx.
\]
As the parameter \(\eta\to 0\) we obtain
\[
\int_\Omega E\cdot\rot(\overline\psi) \dx=i\omega\mu_0\int_\Omega H\cdot\overline\psi \dx.
\]
Finally, by the Green formula, we get Faraday's induction law
\begin{equation}\label{Faraday}
    \rot(E)=i\omega\mu_0 H.
\end{equation}

To derive the effective Ampère-Maxwell law, we recall
the relations \eqref{Mvector}:
\[
\int_Y u\times E^l\dy=M(u)\times E^l\ l=1,2,3
\]
for all \(u\in\{H^1,H^2,H^3,H^{0,1},\dots,H^{0,N}\}\).
Then by linearity we get
\begin{align}\label{Meff}
\int_Y H_0(x,y)\times E^l(y)\dy&=(MH(x)+M_0j(x))\times e_l=(M+M_0\Lambda)H(x)\times e_l,\\
&=: \mathcal{M}_{eff} H(x), \ l=1,2,3.\nonumber
\end{align}

Let $\psi\in C^\infty_0(Q,\mathbb R)$, multiply equation \eqref{rotHeta} with the test function \(\psi(x)E^l(x/\eta)\). Before we continue the following observation should be made:
\begin{itemize}
\item $E^l$ vanishes in $\Sigma$. As a consequence, \(\varepsilon_\eta E_\eta\cdot E^l(\tfrac x\eta)=E_\eta\cdot E^l(\tfrac x\eta)\). The large permittivity term disappears. 

\item $E^l=\nabla\Phi^l$ is rotor-free in $Y$. Hence 
\[\rotx\big[\psi E^l(\tfrac x\eta)\big]=\nabla\psi\times E^l(\tfrac x\eta).\]
\end{itemize}
Integration by parts yields us
\[
-i\omega\varepsilon_0\int_QE_\eta\cdot E^l(\tfrac x\eta)\,\psi\,dx
=\int_QH_\eta\cdot\big(\nabla\psi\times E^l(\tfrac x\eta)\big)\,dx .
\]
By the two-scale convergence, we receive
\begin{align*}
-i\omega\varepsilon_0\int_Q\!\int_YE_0\cdot E^l\,\psi\,dy\,dx&=\int_Q\!\int_YH_0\cdot(\nabla\psi\times E^l)\,dy\,dx\\
&=-\int_Q\nabla\psi\cdot\Big(\int_YH_0\times E^l\,dy\Big)dx,
\end{align*}
and because $\psi$ is arbitrary for all \( l=1,2,3\)
\begin{equation}\label{Eq4.10}
\divx\Big(\int_YH_0(x,y)\times E^l(y)\,dy\Big)=-i\omega\varepsilon_0\int_YE_0(x,y)\cdot E^l(y)\,dy\ x\in Q. 
\end{equation}

In the set $Q\setminus\bar\Omega$ there is no micro-structure, so 
$E_0=E(x)$ and $H_0=H(x)$. Hence
\[
\hat{\mathcal N}(x)=\begin{cases}\mathcal N,&x\in\Omega\\ I,&x\notin\Omega\end{cases},\qquad
\hat{\mathcal M}_{eff}(x)=\begin{cases}M+\mathbf M_0\Lambda,&x\in\Omega\\ I,&x\notin\Omega.\end{cases}
\]
Using the symmetry of the tensor $\mathcal{N}$ and \eqref{Meff}, we obtain
\[
\int_YE_0\cdot E^l\,dy=\big(\hat{\mathcal{N}}E\big)_l,\quad 
\int_YH_0\times E^l\,dy=\big(\hat{\mathcal{M}}_{eff}H\big)\times e_l.
\]

From the elementary formula $\Div(a\times b)=b\cdot\rot a-a\cdot\rot b$ for the constant vector $e_l$
\[
\divx\big((\hat{\mathcal{M}}_{eff}H)\times e_l\big)
=e_l\cdot\rot(\hat{\mathcal{M}}_{eff}H).
\]
This gives us the homogenized Ampère-Maxwell law 
\[\rot(\hat{\mathcal{M}}_{eff}H)=-i\omega\varepsilon_0\hat{\mathcal{N}}E.\]

Collecting the previous considerations we get 
\begin{theorem}\label{Main}
Let $\Omega$ be a fixed bounded open subset of $\RR^3$ and $\Sigma_\eta$ be defined by \eqref{Se}.  Let $R>0$ be such that $\Sigma_\eta\subseteq\overline\Omega\subset B_R$. If $(E_\eta,H_\eta)$ are solutions of \eqref{rotEeta}, \eqref{rotHeta}, with $\epsilon_\eta$ given by \eqref{epseta} and $E_\eta\wto E$, $H_\eta\wto H$, weakly in $L^2(B_R)$, with $E,H$ given by \eqref{weakEH} then
the limit electromagnetic field $(E,H)$ 
satisfies the following homogenized system
\begin{align*}
\rot\, E&=i\omega\mu_0 H, \\
\rot\big(\hat{\mathcal M}_{eff}H\big)&=
-i\omega\varepsilon_0\hat{\mathcal N}E,
\end{align*}
where
\[
\hat{\mathcal N}(x)=\begin{cases}\mathcal N,&x\in\Omega\\ I,&x\notin\Omega\end{cases},\quad
\hat{\mathcal M}_{eff}(x)=\begin{cases}M+\mathbf M_0\Lambda,&x\in\Omega\\ I,&x\notin\Omega.\end{cases}
\]
\end{theorem}

\section{Appendix}\label{Tt}

Here we recall the notion of two-scale convergence and the main properties needed in the paper.

\begin{definition}[Two-scale convergence]
    A sequence of functions $\{u_\varepsilon\} \subset L^2(\Omega)$ is said to two-scale converge to a limit function $u_0 \in L^2(\Omega \times Y)$, denoted by $u_\varepsilon \overset{2}{\rightharpoonup} u_0$, if for every test function $\psi \in \mathcal{D}(\Omega; C^\infty_{\#}(Y))$ we have
    \[
    \lim_{\varepsilon \to 0} \int_\Omega u_\varepsilon(x) \psi\left(x, \frac{x}{\varepsilon}\right) \mathrm{d}x = \int_\Omega \int_Y u_0(x, y) \psi(x, y) \, \mathrm{d}y  \mathrm{d}x.
    \]
\end{definition}
\begin{theorem}\label{2scale-comp} Let $A_\eta\in L^2(\Omega)$ be bounded in the $L^2$-norm. Then, 
   $\exists A_0(x,y)\in L^2(\Omega\times Y)$, and a subsequence, not relabeled, such that $A_\eta\2to  A_0(x,y)$,  as $\eta\to 0$.
\end{theorem}

\begin{theorem}\label{2srd} Let $A_\eta\in L^2(\Omega;\RR^3)$.
    If $A_\eta\2to A_0(x,y)$, then $\eta\rot A_\eta\2to \roty A_0(x,y)$, and $\eta\Div A_\eta\2to \divy A_0(x,y)$, as $\eta\to 0$.
\end{theorem}

\begin{theorem}\label{rotdiv}
If $u\in L^2(Y; \CC^3)$ is periodic and  such that $\rot u, \Div u\in L^2(Y;\CC^3)$, then $u\in W^{1,2}_\per(Y;\CC^3)$ and 
$$
\int_Y|Du|^2\, dy=\int_Y|\rot u|^2\, dy + \int_Y|\Div u|^2\, dy
$$
\end{theorem}
For the proof, see \cite[Lemma 4.7]{Bo15}.



\par\egroup
\end{document}